\documentclass[11pt]{article}

\usepackage[a4paper,margin=27mm]{geometry}
\usepackage[T1]{fontenc}
\usepackage{lmodern}
\usepackage{microtype}
\usepackage{amsmath,amssymb,amsthm,mathtools,mathrsfs,bm}
\usepackage{xcolor}
\usepackage{enumitem}
\usepackage{cite}
\usepackage[colorlinks=true,linkcolor=red,citecolor=blue,urlcolor=blue]{hyperref}

\newtheorem{theorem}{Theorem}[section]
\newtheorem{lemma}[theorem]{Lemma}
\newtheorem{proposition}[theorem]{Proposition}
\newtheorem{corollary}[theorem]{Corollary}
\newtheorem{conjecture}{Conjecture}

\newcommand{\F}{\mathbb F}
\newcommand{\cI}{\mathcal I}

\newcommand{\Cay}{\operatorname{Cay}}

\newcommand{\vnu}{\bm{\nu}}

\title{On the cycle-length conjecture for Wenger graphs over sufficiently large finite fields}

\author{Fuyuan Yang$^{1,3}$, Hongyan Cai$^{2}$, Chao Zhang$^{3}$, Qiang Sun$^{4,*}$}
\date{}

\begin{document}
\maketitle

\footnotetext[1]{School of General Education, Moutai Institute, 564507, Renhuai, China.}
\footnotetext[2]{Department of Mathematics, School of Mathematics and Statistics, Guizhou University, 550025, Guiyang, China.}
\footnotetext[3]{State Key Laboratory of Public Big Data, School of Mathematics and Statistics, Guizhou University, Guiyang, 550025, China.}
\footnotetext[4]{School of Mathematical Science, Yangzhou University, 225002, Yangzhou, China.}
\renewcommand{\thefootnote}{}
\footnotetext[5]{E-mail addresses: fyyang9@163.com (F. Yang), sally-chy@163.com (H. Cai), zhangc@amss.ac.cn (C. Zhang).}
\renewcommand{\thefootnote}{*}
\footnotetext[6]{Corresponding author. E-mail: qsun1987@163.com.}

\begin{abstract}
Let $\F_q$ be the finite field of order $q=p^e$ and let $1\le n\le q-1$.  Wenger graphs $W_n(q)$ are regular bipartite graphs originating in extremal problems for even cycles.  The Wang--Lazebnik--Thomason cycle-length conjecture predicts cycles of every even length $2k$ with $4\le k\le q^{n+1}$ and $k\ne5$.  We prove that $W_n(q)$ has a cycle of length $2k$ for every $4\le k\le (2q+1)q^{n-1}$, $k\ne5$, and that $W_n(q)$ is Hamiltonian.  Moreover, for every fixed $n\ge1$, we establish the full conjectured range over all sufficiently large finite fields.  The proofs use Hamming-grid incidence constructions, a Cayley digraph quotient, switching constructions, and spectral methods.
\end{abstract}



\section{Introduction}

Throughout, $q=p^e$ is a prime power, $p$ is prime, and $\F_q$ is the field with $q$ elements.  For $n\ge1$, the \emph{Wenger graph} $W_n(q)$ is the bipartite graph with vertex classes $\mathcal P=\{(p_1,\ldots,p_{n+1}):p_i\in\F_q\}$ and $\mathscr L=\{[\ell_1,\ldots,\ell_{n+1}]:\ell_i\in\F_q\}$, two disjoint copies of $\F_q^{n+1}$.  We write $(p)=(p_1,\ldots,p_{n+1})$ and $[\ell]=[\ell_1,\ldots,\ell_{n+1}]$; vertices in the same class are not adjacent, and $(p)$ is adjacent to $[\ell]$ precisely when
\begin{equation}\label{eq:recursive}
 p_j+\ell_j=p_1\ell_{j-1},\qquad 2\le j\le n+1.
\end{equation}
Each part has $q^{n+1}$ vertices, and $W_n(q)$ is $q$-regular.  The parenthesized $(p)$ denotes a point vertex, whereas $p$ without parentheses denotes the characteristic prime.  Wenger labels and all vectors in $\F_q^d$ are written as row vectors; whenever a column vector is needed, the transpose is displayed explicitly.  We call $k$ the \emph{half-length} of a cycle of length $2k$.  Wenger's original construction arose in extremal problems for even cycles~\cite{Wenger91}.  Subsequent work has addressed its algebraic and geometric representations, spectrum, symmetry, and related
incidence structures~\cite{LW01,LV02,CLL14,CLWWW15,YSZ22,YSZ23,LW26}. In particular, Conlon~\cite{Conlon21} recast Wenger's extremal constructions for $C_4$, $C_6$, and $C_{10}$ as point--line incidence graphs.

More broadly, pancyclicity is a classical strengthening of Hamiltonicity~\cite{Bondy71}, and connected Cayley graphs on abelian groups of valency at least $3$ are even edge-pancyclic~\cite{ABM13}.  Cycle lengths in Wenger graphs were first studied systematically by Shao, He and Shan~\cite{SHS08}.  They proved a vertex-prescribed existence result for the range $4\le k\le2p$, $k\ne5$, when $n\ge2$.  Wang, Lazebnik and Thomason~\cite{WLT20} extended this to $4\le k\le4p+1$, $k\ne5$, when $p\ge3$, and obtained a further parameter-dependent range.  Since the linearized Wenger graph $L_1(q)$ is $W_1(q)$, Wang~\cite{Wang17} also proved, for $p\ge3$, that $W_1(q)$ contains a $2k$-cycle for every $3\le k\le p^2$; in particular, $W_1(p)$ is completely covered for every odd prime $p$.  Alexander noted, using a spectral Hamiltonicity criterion, that $W_n(q)$ is Hamiltonian for fixed $n$ and sufficiently large $q$~\cite{Alexander16}; see also~\cite{LW26}.

The Wenger graph $W_n(q)$ is connected if and only if $1\le n\le q-1$; for $n\ge q$, each connected component is isomorphic to $W_{q-1}(q)$~\cite{CLL14,LW26}.  The graphs $W_n(q)$ are also edge-transitive~\cite{LV02,CLL14}.  We therefore formulate both the conjecture and our main results on the connected range $1\le n\le q-1$. Wang, Lazebnik and Thomason \cite{WLT20} proposed the following conjecture.

\begin{conjecture}\label{conj:WLT}
Let $q\ge3$ be a prime power and $1\le n\le q-1$.  Then $W_n(q)$ contains a cycle of length $2k$ for every integer $k$ with $4\le k\le q^{n+1}$ and $k\ne5$.
\end{conjecture}

The constructive part of the paper uses the \emph{Hamming graph} $H_d(q)=K_q^{\square d}$, where $d\ge2$ and $K_q$ is the complete graph on $\F_q$.  Its vertex set is $\F_q^d$; two distinct vertices are adjacent exactly when they differ in one coordinate.  For a row vector $\bm x=(x_1,\ldots,x_d)\in\F_q^d$ and $1\le i\le d$, let $E_i$ be the $i$th standard row vector and define the \emph{coordinate line} $L_i(\bm x)=\{\bm x+tE_i:t\in\F_q\}$.  Each Hamming edge lies on a unique coordinate line.  A path or cycle is \emph{line-rainbow} if its edges lie on distinct coordinate lines.  Edges on different parallel coordinate lines may have the same coordinate direction.

Let $\cI_d(q)$ be the \emph{coordinate-line incidence graph}.  Its two vertex classes are the points $\bm x\in\F_q^d$ and the distinct coordinate lines $L_i(\bm x)$, with each line counted only once even when represented by several points $\bm x$; a point vertex $\bm x$ is adjacent to a line vertex $L$ if and only if $\bm x\in L$, and there are no other edges.  Thus a line-rainbow simple $k$-cycle in $H_d(q)$ lifts to a simple $2k$-cycle in $\cI_d(q)$.
A line-rainbow cycle is called \emph{saturated} if it uses every coordinate line.

The generalized base-$q$ hypercube $H_d(q)$ is known to be pancyclic for $q\ge3$~\cite{HF08}, and further pancyclicity-type properties of the same graphs were studied in~\cite{FH12}.  These results concern ordinary cycles.  A coordinate line induces a copy of $K_q$, so an ordinary cycle may use several edges from the same coordinate line; for example, all three edges of a triangle contained in one such $K_q$ lie on the same coordinate line.  Our line-rainbow condition forbids this: each coordinate line may contribute at most one edge.  Thus ordinary pancyclicity does not imply the cycle property required below.  Indeed, $H_d(q)$ has exactly $dq^{d-1}$ coordinate lines, so every line-rainbow cycle has length at most $dq^{d-1}$; when $d<q$, a Hamilton cycle of $H_d(q)$ cannot be line-rainbow.

We first obtain a uniform non-asymptotic interval and the Hamilton endpoint throughout the connected range.

\begin{theorem}\label{thm:general}
Let $q=p^e\ge3$ and $1\le n\le q-1$.  Then $W_n(q)$ contains a cycle of length $2k$ for every $4\le k\le(2q+1)q^{n-1}$ with $k\ne5$.  Moreover, $W_n(q)$ has a Hamilton cycle.
\end{theorem}

For fixed dimension, we obtain the full range predicted by Conjecture~\ref{conj:WLT} over all sufficiently large fields.

\begin{theorem}\label{thm:large-field}
For every integer $n\ge1$ there exists $Q(n)\ge n+1$ such that, for every prime power $q\ge Q(n)$, the graph $W_n(q)$ contains a cycle of length $2k$ for every integer $k$ with $4\le k\le q^{n+1}$ and $k\ne5$.
\end{theorem}

Since Wenger graphs are edge-transitive~\cite{LV02,CLL14}, every cycle length asserted in Theorems~\ref{thm:general} and~\ref{thm:large-field} can also be realized through any prescribed edge.

The relation with Hamming graphs becomes exact at the boundary $n=q-1$: we prove that $W_{q-1}(q)\cong\cI_q(q)$.  Consequently the boundary case of Conjecture~\ref{conj:WLT} is equivalent to proving that $H_q(q)$ contains a line-rainbow $k$-cycle for every $4\le k\le q^q$, $k\ne5$.  Our Hamilton argument in particular gives, without any field-size hypothesis, a line-rainbow Hamilton cycle of $H_q(q)$ using every coordinate line exactly once.

We use three complementary ideas.  The moment-curve representation $\vnu(t)=(1,t,\ldots,t^n)$ realizes $W_n(q)$ as the incidence graph $W'_n(q)$ and, together with a Vandermonde change of basis, embeds $\cI_{n+1}(q)$ into $W_n(q)$; this Hamming-grid reduction is the basis of our explicit cycle constructions.  Independently, contracting a natural perfect matching of $W_n(q)$ produces a connected Cayley digraph of a $p$-group, so Witte's theorem~\cite{Witte86} gives Hamiltonicity throughout the connected range.  Finally, switching constructions join the available short-cycle ranges to a long-cycle range obtained from the Wenger spectrum~\cite{CLL14}, the random-submatrix estimate of Ferber, Han, Mao and Vershynin~\cite{FHMV25}, and the bipartite Hamiltonicity theorem of Byrne and Tait~\cite{BT24}.  For related spectral Hamiltonicity results, see~\cite{GMS24}; for a recent robust Hamiltonicity theorem for regular sublinear expanders, see Brada\v c and Janzer~\cite{BJ26}.

The paper is organized as follows.  Section~\ref{sec:model} gives the incidence representation, Section~\ref{sec:basic} proves Theorem~\ref{thm:general}, and Section~\ref{sec:bridge} proves Theorem~\ref{thm:large-field}.

\section{An incidence model and the Hamming graph}\label{sec:model}

The recursive model \eqref{eq:recursive} is the one used by Cioab\u a, Lazebnik and Li~\cite{CLL14}.

Put $d=n+1$ and $\vnu(x)=(1,x,x^2,\ldots,x^n)\in\F_q^d$ for $x\in\F_q$.  For a point vertex $(p)=(p_1,\ldots,p_{n+1})$ of the recursive model \eqref{eq:recursive}, define $c_1((p))=0$ and $c_j((p))=-\sum_{r=2}^{j}p_1^{\,j-r}p_r$ for $2\le j\le n+1$, and put $\bm c((p))=(c_1((p)),\ldots,c_d((p)))$.  Define the affine line $\mathcal L_{(p)}=\bm c((p))+\F_q\vnu(p_1)\subseteq\F_q^d$.  For a line vertex $[\ell]=[\ell_1,\ldots,\ell_d]$, write $\bm\ell=(\ell_1,\ldots,\ell_d)$ for its row coordinate vector.  Let $W'_n(q)$ be the bipartite graph with vertex classes $\{\mathcal L_{(p)}:(p)\in\mathcal P\}$ and the original set $\mathscr L=\{[\ell]:\ell\in\F_q^d\}$, where $\mathcal L_{(p)}$ is adjacent to $[\ell]$ exactly when $\bm\ell\in\mathcal L_{(p)}$.

\begin{lemma}\label{lem:moment}
The map $(p)\mapsto\mathcal L_{(p)}$ and $[\ell]\mapsto[\ell]$ is an isomorphism $W_n(q)\cong W'_n(q)$.  Moreover, as $(p)$ varies, the vertices $\mathcal L_{(p)}$ are precisely all affine lines in $\F_q^d$ whose direction belongs to $\{\vnu(x):x\in\F_q\}$.
\end{lemma}

\begin{proof}
Write $x=p_1$ and $t=\ell_1$.  By \eqref{eq:recursive}, $[\ell]$ is adjacent to $(p)$ in $W_n(q)$ exactly when $\ell_j=x\ell_{j-1}-p_j$ for $2\le j\le n+1$.  Induction gives $\ell_j=x^{j-1}t-\sum_{r=2}^{j}x^{j-r}p_r=c_j((p))+tx^{j-1}$, so $\bm\ell=\bm c((p))+t\vnu(x)\in\mathcal L_{(p)}$.  Thus the adjacency relation of $W_n(q)$ is exactly the incidence relation defining $W'_n(q)$.

Fix $x\in\F_q$.  Every affine line parallel to $\vnu(x)$ has a unique representation $\bm c+\F_q\vnu(x)$ with first coordinate $c_1=0$.  For $p_1=x$, the map $(p_2,\ldots,p_{n+1})\mapsto(c_2((p)),\ldots,c_{n+1}((p)))$ is triangular with diagonal entries $-1$, hence bijective.  Therefore $(p)\mapsto\mathcal L_{(p)}$ is a bijection onto all affine lines with direction $\vnu(x)$, proving the lemma.
\end{proof}

The model $W'_n(q)$ also makes edge-transitivity explicit.  For $a\in\F_q$, the binomial identities $(t+a)^j=\sum_{i=0}^j\binom ji a^{j-i}t^i$ define an invertible linear map $B_a:\F_q^d\to\F_q^d$ on row vectors such that $B_a(\vnu(t))=\vnu(t+a)$.  Given incidences $\bm\ell\in\mathcal L_{(p)}$ and $\bm\ell'\in\mathcal L_{(p')}$, choose $a$ so that $B_a$ sends the direction of $\mathcal L_{(p)}$ to that of $\mathcal L_{(p')}$, and then translate by $\bm\ell'-B_a(\bm\ell)$.  The resulting affine map sends $(\mathcal L_{(p)},[\ell])$ to $(\mathcal L_{(p')},[\ell'])$.  Hence $W'_n(q)$, and therefore $W_n(q)$, is edge-transitive in every characteristic.

\begin{lemma}\label{lem:gridembed}
Let $1\le n\le q-1$ and $d=n+1$.  Then $W_n(q)$ contains a subgraph isomorphic to $\cI_d(q)$.
\end{lemma}

\begin{proof}
Choose distinct $x_1,\ldots,x_d\in\F_q$ and put
\[
V=[\,\vnu^T(x_1)\ \cdots\ \vnu^T(x_d)\,]=(x_i^{\,j-1})_{1\le j,i\le d}.
\]
This is a Vandermonde matrix, so $\det V=\prod_{1\le i<j\le d}(x_j-x_i)\ne0$.  For row vectors define $T(\bm z)=\bm zV^T$.  Since $E_iV^T=\vnu(x_i)$, the definition $L_i(\bm z)=\bm z+\F_qE_i$ gives $T(L_i(\bm z))=\bm zV^T+\F_q\vnu(x_i)$.

Map a point vertex $\bm z$ of $\cI_d(q)$ to the Wenger line-side vertex $[\ell]$ whose row label satisfies $(\ell_1,\ldots,\ell_d)=\bm zV^T$, and map a coordinate-line vertex $L_i(\bm y)$ to the affine-line vertex $\bm yV^T+\F_q\vnu(x_i)$ of $W'_n(q)$.  This line map is well defined: if $L_i(\bm y)=L_i(\bm y')$, then $\bm y'-\bm y\in\F_qE_i$, so $(\bm y'-\bm y)V^T\in\F_q\vnu(x_i)$ and the two image affine lines coincide.  Moreover,
\[
\bm z\in L_i(\bm y)\quad\Longleftrightarrow\quad \bm zV^T\in \bm yV^T+\F_q\vnu(x_i),
\]
so incidence is preserved.  Since $V$ is invertible and the directions $\vnu(x_i)$ are distinct, the maps on both vertex classes are injective.  Thus $\cI_d(q)$ is a subgraph of $W'_n(q)\cong W_n(q)$.
\end{proof}

At the boundary $n=q-1$, the preceding embedding is an isomorphism.

\begin{proposition}\label{prop:boundary-iso}
For every prime power $q$, we have $W_{q-1}(q)\cong\cI_q(q)$.  Under this isomorphism, simple $2\ell$-cycles of $W_{q-1}(q)$ correspond exactly to line-rainbow simple $\ell$-cycles of $H_q(q)$.
\end{proposition}

\begin{proof}
Take $x_1,\ldots,x_q$ to be all elements of $\F_q$ in Lemma~\ref{lem:gridembed}.  Since $V$ is invertible, $\bm z\mapsto\bm zV^T$ is a bijection of $\F_q^q$; hence the point-side map in Lemma~\ref{lem:gridembed} is onto the line-side vertices of $W'_{q-1}(q)$.  By Lemma~\ref{lem:moment}, every affine-line vertex of $W'_{q-1}(q)$ has one of the $q$ directions $\vnu(x_i)$, so $L_i(\bm z)\mapsto\bm zV^T+\F_q\vnu(x_i)$ is also onto.  Therefore $\cI_q(q)\cong W'_{q-1}(q)\cong W_{q-1}(q)$.

A simple cycle of $\cI_q(q)$ alternates between distinct point vertices $\bm x\in\F_q^q$ and distinct coordinate-line vertices $L_i(\bm x)$.  Reading only its point vertices gives a simple cycle in $H_q(q)$, and its successive Hamming edges lie on exactly those distinct coordinate lines $L_i(\bm x)$.  This is precisely the line-rainbow condition; reversing the construction gives the converse.
\end{proof}

\begin{lemma}\label{lem:noC5}
No Hamming graph $H_d(q)$ contains a line-rainbow $5$-cycle.
\end{lemma}

\begin{proof}
In a closed Hamming walk, every coordinate direction that occurs must occur at least twice, because changing a coordinate only once cannot return that coordinate to its initial value.  Hence a $5$-cycle uses at most two coordinate directions.  It cannot use only one, since two consecutive edges in the same direction share their coordinate line and would violate the line-rainbow condition.  Thus exactly two directions occur, with multiplicities $3$ and $2$.  But a cyclic sequence of odd length cannot alternate between two symbols, so two consecutive edges have the same direction, again a contradiction.
\end{proof}

The automorphism group generated by coordinate permutations and independent permutations of the alphabet in each coordinate acts transitively on the edges of $H_d(q)$ and preserves coordinate lines.  We shall use this elementary edge-transitivity repeatedly.

\section{Proof of Theorem~\ref{thm:general}}\label{sec:basic}
\subsection{Line-rainbow paths and cycles}

For integers $a\le b$, write $[a,b]_{\mathbb Z}=\{a,a+1,\ldots,b\}$; if $S\subseteq\mathbb Z$ and $s\ge1$, let $sS$ denote the $s$-fold sumset.

\begin{lemma}\label{lem:2d}
Let $q\ge3$, and let $\bm a,\bm b\in V(H_2(q))=\F_q^2$ be distinct vertices lying on the same coordinate line $L_i(\bm x)$ of $H_2(q)$.  For every $m\in\{1\}\cup[3,2q]_{\mathbb Z}$, there is a simple line-rainbow path of length $m$ from $\bm a$ to $\bm b$ in $H_2(q)$.
\end{lemma}

\begin{proof}
By a coordinate permutation and independent permutations of the symbols in the two coordinates, it is enough to join $(0,0)$ to $(0,1)$.  Let $K_{q,q}$ have bipartition $\{R_r:r\in\F_q\}\cup\{C_c:c\in\F_q\}$, and identify its edge $R_rC_c$ with the vertex $(r,c)$ of $H_2(q)$.  Under this identification, the edges of $K_{q,q}$ incident with $R_r$ correspond exactly to the vertices on the coordinate line $L_2((r,0))=\{(r,t):t\in\F_q\}$, while those incident with $C_c$ correspond to $L_1((0,c))=\{(t,c):t\in\F_q\}$.

Hence, if $v_1,\ldots,v_m$ are distinct vertices of $K_{q,q}$, alternating between the two parts, with $R_0C_0$ incident with $v_1$ and $R_0C_1$ incident with $v_m$, then
\[
R_0C_0,\ v_1v_2,\ldots,v_{m-1}v_m,\ R_0C_1
\]
is a path in $H_2(q)$: the $i$th Hamming edge lies on the coordinate line corresponding to the common endpoint $v_i$.  Since the $v_i$ are distinct, these coordinate lines are distinct, so the path is line-rainbow by definition.  It is simple provided neither endpoint edge $R_0C_0,R_0C_1$ occurs internally.

The direct Hamming edge gives $m=1$.  A line-rainbow path of length $2$ is impossible in this model: if the first common endpoint is $C_0$, the intermediate $K_{q,q}$-edge must be $C_0R_0=R_0C_0$ in order to meet the terminal edge; if the first common endpoint is $R_0$, then using a different second common endpoint forces the intermediate edge to be $R_0C_1$.  Thus a simple intermediate edge does not exist.

For $m=2t+1$, $1\le t\le q-1$, choose an alternating sequence beginning with $C_0$ and ending with $C_1$, using $t$ distinct nonzero row vertices and $t+1$ distinct column vertices.  For $m=2t$, $2\le t\le q-1$, begin with $R_0$ and end with $C_1$, use $t$ distinct row vertices and $t$ distinct nonzero column vertices, and choose the second vertex different from $C_1$.  Finally, for $m=2q$, fix an enumeration $\F_q=\{\gamma_0,\gamma_1,\ldots,\gamma_{q-1}\}$ with $\gamma_0=0$ and $\gamma_1=1$.
Interleave the column sequence $C_{\gamma_0},C_{\gamma_1},C_{\gamma_3}, \ldots,C_{\gamma_{q-1}},C_{\gamma_2}$
(with $C_{\gamma_0},C_{\gamma_1},C_{\gamma_2}$ when $q=3$) with the row sequence
$R_{\gamma_1},R_{\gamma_2},\ldots,R_{\gamma_{q-1}},R_{\gamma_0}$.  In each case all $v_i$ are distinct and neither endpoint edge occurs internally, so the corresponding Hamming path is simple and line-rainbow.
\end{proof}

\begin{lemma}\label{lem:sumset}
Let $M\ge4$ and set $P_M=\{1\}\cup[3,M]_{\mathbb Z}$.  For every integer $s\ge1$, the $s$-fold sumset satisfies $sP_M=\{s\}\cup[s+2,sM]_{\mathbb Z}$.
\end{lemma}

\begin{proof}
Subtract $1$ from every summand and put $R=M-1\ge3$.  We need only show $s(\{0\}\cup[2,R]_{\mathbb Z})=\{0\}\cup[2,sR]_{\mathbb Z}$.  For $2\le z\le sR$, write $z=aR+b$ with $0\le b<R$.  If $b=0$, use $a\le s$ copies of $R$.  If $b\ge2$, then $a\le s-1$ and $z$ is the sum of $a$ copies of $R$ and one copy of $b$.  If $b=1$, then $1\le a\le s-1$ and $z=(a-1)R+(R-1)+2$, again using at most $s$ nonzero summands.  Fill the remaining positions with zeros.  This proves the stated sumset identity.
\end{proof}

Define
\begin{equation}\label{eq:Md}
M_2=2q,
\qquad
M_d=q(M_{d-1}+1)-1\quad(d\ge3).
\end{equation}
Thus
\begin{equation}\label{eq:Mdclosed}
M_d=(2q+1)q^{d-2}-1.
\end{equation}

\begin{lemma}\label{lem:basicpaths}
Let $q\ge3$ and $d\ge2$.  Any two distinct vertices $\bm a,\bm b\in V(H_d(q))=\F_q^d$ lying on the same coordinate line $L_i(\bm x)$ can be joined in $H_d(q)$ by a simple line-rainbow path of every length $m\in P_{M_d}$.
\end{lemma}

\begin{proof}
We induct on $d$, with Lemma~\ref{lem:2d} as the base.  Suppose $d\ge3$ and put $M=M_{d-1}$.  Write $\F_q^d=\F_q^{d-1}\times\F_q$ and call $\F_q^{d-1}\times\{z\}$ the layer $z$.  After permuting coordinates, assume that $\bm a,\bm b$ lie in layer $0$ and that their common coordinate line uses one of the first $d-1$ directions.

Fix $1\le s\le q$ and choose $m_0,\ldots,m_{s-1}\in P_M$.  For $s=1$, apply the induction hypothesis inside layer $0\cong H_{d-1}(q)$.  Let $s\ge2$.  Choose in layer $0$ a line-rainbow path $Q_0$ of length $m_0$ from $\bm a$ to $\bm b$, and choose an edge $(\bm c,0)(\bm c',0)$ of $Q_0$, where $\bm c,\bm c'\in\F_q^{d-1}$.  If this edge lies on the coordinate line $L_j(\bm c)$ of $H_{d-1}(q)$, choose distinct
$\bm c=\bm c_0,\bm c_1,\ldots,\bm c_{s-1}=\bm c'$
on $L_j(\bm c)$ and distinct nonzero layers $z_1,\ldots,z_{s-1}$.

For $1\le i\le s-1$, the induction hypothesis in layer $z_i$ gives a line-rainbow path $Q_i$ of length $m_i$ from $(\bm c_{i-1},z_i)$ to $(\bm c_i,z_i)$.  Delete $(\bm c,0)(\bm c',0)$ from $Q_0$ and replace it by
\[
(\bm c_0,0)\to(\bm c_0,z_1)
\xrightarrow{Q_1}(\bm c_1,z_1)\to(\bm c_1,z_2)
\xrightarrow{Q_2}\cdots
\xrightarrow{Q_{s-1}}(\bm c_{s-1},z_{s-1})
\to(\bm c_{s-1},0).
\]
The $s$ joining edges replace the one deleted edge, so the new path has length
$\sum_{i=0}^{s-1}m_i+s-1$.

The paths $Q_i$ lie in distinct layers, so their vertex sets are pairwise disjoint and their coordinate lines in the first $d-1$ directions are distinct.  The joining edges meet these paths only at their prescribed endpoints and lie on the distinct lines $L_d((\bm c_i,0))$, $0\le i\le s-1$.  Hence the new path is simple and line-rainbow.

Since $m_i\in P_M=\{1\}\cup[3,M]_{\mathbb Z}$, Lemma~\ref{lem:sumset} gives
$m_0+\cdots+m_{s-1}\in\{s\}\cup[s+2,sM]_{\mathbb Z}$.
Adding $s-1$, the possible lengths are therefore
$\{2s-1\}\cup[2s+1,s(M+1)-1]_{\mathbb Z}$.
As $1\le s\le q$, these intervals overlap because $M\ge6$, and together with the direct edge they give $P_{q(M+1)-1}=P_{M_d}$ by \eqref{eq:Md}.
\end{proof}
\begin{proposition}\label{prop:basiccycles}
For $q\ge3$ and $d\ge3$, the graph $H_d(q)$ contains a line-rainbow simple $k$-cycle for every $4\le k\le(2q+1)q^{d-2}$ with $k\ne5$.
\end{proposition}

\begin{proof}
Put $M=M_{d-1}$ and write $\F_q^d=\F_q^{d-1}\times\F_q$.  Choose $2\le s\le q$ distinct anchors $\bm a_0,\ldots,\bm a_{s-1}$ on one coordinate line $L_j(\bm a_0)$ of $H_{d-1}(q)$, put $\bm a_s=\bm a_0$, and choose distinct layers $z_0,\ldots,z_{s-1}\in\F_q$.  In layer $z_i$, Lemma~\ref{lem:basicpaths} gives a line-rainbow path of length $m_i\in P_M$ from $(\bm a_i,z_i)$ to $(\bm a_{i+1},z_i)$.  Join its endpoint $(\bm a_{i+1},z_i)$ to $(\bm a_{i+1},z_{i+1})$ (indices modulo $s$) by an edge on the line $L_d((\bm a_{i+1},0))$.

The $s$ layer paths lie in distinct layers, and the $s$ joining edges lie on distinct $d$th-coordinate lines because the anchors $\bm a_i$ are distinct.  Hence the resulting cycle in $H_d(q)$ is simple and line-rainbow, with length $k=\sum_{i=0}^{s-1}m_i+s$.  Lemma~\ref{lem:sumset} gives, for fixed $s$, the lengths $\{2s\}\cup[2s+2,s(M+1)]_{\mathbb Z}$.  Their union over $2\le s\le q$ is $\{4\}\cup[6,q(M+1)]_{\mathbb Z}$, and \eqref{eq:Mdclosed} gives $q(M+1)=(2q+1)q^{d-2}$.
\end{proof}

\begin{proposition}\label{prop:n1-short}
For every prime power $q\ge3$, the graph $W_1(q)$ contains a cycle of length $2k$ for every $4\le k\le2q+1$.
\end{proposition}

\begin{proof}
Choose distinct $x_1,x_2,x_3\in\F_q$ and put $V=[\,\vnu^T(x_1)\ \vnu^T(x_2)\,]$.  As in Lemma~\ref{lem:gridembed}, the invertible map $T(\bm z)=\bm zV^T$ sends the two coordinate directions of $H_2(q)$ to the directions $\vnu(x_1),\vnu(x_2)$.  Let $\bm w=\vnu(x_3)(V^T)^{-1}=(a,b)$.  Since $x_3\ne x_1,x_2$, both $a$ and $b$ are nonzero.

Fix $3\le m\le2q$.  In the $K_{q,q}$ model used in Lemma~\ref{lem:2d}, the Hamming vertices $\bm0$ and $\bm w=(a,b)$ correspond to the disjoint edges $R_0C_0$ and $R_aC_b$.  We choose distinct alternating vertices $v_1,\ldots,v_m$ joining these two edges.  If $m=2t+1$, choose a sequence from $R_0$ to $R_a$ using $t+1$ distinct row vertices and $t$ distinct column vertices, with the first column different from $C_0$ and the last different from $C_b$.  If $m=2t$, choose a sequence from $R_0$ to $C_b$ using $t$ distinct vertices in each part, with the first column different from $C_0$ and the last row different from $R_a$.  Such choices exist for the indicated ranges because $q\ge3$.  Then
\[
R_0C_0,\ v_1v_2,\ldots,v_{m-1}v_m,\ R_aC_b
\]
is a simple line-rainbow $m$-edge path in $H_2(q)$, by the same $K_{q,q}$ interpretation as in Lemma~\ref{lem:2d}.

Applying $T$ to its vertices and coordinate lines gives an incidence path in $W'_1(q)$ from the line-side vertex $[0,0]$ to $[1,x_3]$, using only affine-line vertices of directions $\vnu(x_1)$ and $\vnu(x_2)$.  The affine line $\F_q\vnu(x_3)$ contains the associated affine points $(0,0)$ and $(1,x_3)$ and has a third direction, so adding this affine-line vertex closes the path to a simple cycle of length $2(m+1)$.  Since $m$ ranges from $3$ to $2q$, the half-length $k=m+1$ ranges from $4$ to $2q+1$.
\end{proof}

For $n\ge2$, take $d=n+1$ in Proposition~\ref{prop:basiccycles} and apply Lemma~\ref{lem:gridembed}; the case $n=1$ is Proposition~\ref{prop:n1-short}.  These results prove the cycle-length assertion of Theorem~\ref{thm:general}.  The prescribed-edge form follows from the edge-transitivity of $W_n(q)$.

\subsection{Hamilton cycles from a Cayley quotient}\label{sec:cayley}

For this subsection we use the equivalent \emph{monomial model} of the Wenger graph~\cite{LV02,CLL14}.  Its point and line vertices are $(P)=(P_1,\ldots,P_{n+1})$ and $[L]=[L_1,\ldots,L_{n+1}]$, respectively, with
\begin{equation}\label{eq:intro-monomial}
 P_j+L_j=P_1L_1^{j-1},\qquad 2\le j\le n+1.
\end{equation}
This model is isomorphic to the recursive model \eqref{eq:recursive} by a triangular change of coordinates and an interchange of the two vertex classes; see~\cite{CLL14}.  Change signs in the last $n$ line coordinates and denote the two vertex classes by $\{P(a,b):a\in\F_q,\ b\in\F_q^n\}$ and $\{L(t,r):t\in\F_q,\ r\in\F_q^n\}$.  Here $L(t,r)$ denotes a Wenger line-side vertex, not a Hamming coordinate line $L_i(\bm x)$; moreover, $b,r$ and $w(t)=(t,t^2,\ldots,t^n)$ are row vectors in $\F_q^n$.  Then adjacency is
\begin{equation}\label{eq:vector-incidence}
P(a,b)\sim L(t,r)
\quad\Longleftrightarrow\quad
b=r+a w(t).
\end{equation}

For $c\in\F_q$, let
\begin{equation}\label{eq:Mc}
\mathscr M_c=\{P(a,b)L(t,r)\in E(W_n(q)):a-t=c\}.
\end{equation}

\begin{lemma}\label{lem:matching}
Each $\mathscr M_c$ is a perfect matching, and $E(W_n(q))=\mathop{\dot\bigcup}_{c\in\F_q}\mathscr M_c$.
\end{lemma}

\begin{proof}
For $P(a,b)$, an incident edge in $\mathscr M_c$ must have $t=a-c$, and then \eqref{eq:vector-incidence} uniquely forces $r=b-aw(a-c)$.  Conversely, for $L(t,r)$ one must have $a=t+c$, and then $b=r+(t+c)w(t)$ is forced.  Thus every vertex is incident with exactly one edge of $\mathscr M_c$.  The value $c=a-t$ is unique for every edge.
\end{proof}

Contract all edges of $\mathscr M_0$.  Write $\Omega=\F_q^{n+1}$.  For $\xi=(\xi_0,\xi_1,\ldots,\xi_n)=(a,b)\in\Omega$, let $P_\xi=P(a,b)$ and let $L_\xi=L(a,b-aw(a))$ be the unique line-side vertex matched to $P_\xi$ by $\mathscr M_0$.  We label the contracted pair $\{P_\xi,L_\xi\}$ by $\xi$.  For $c\in\F_q$, define
\begin{equation}\label{eq:Tc}
T_c(\xi_0,\xi_1,\ldots,\xi_n)
=(\xi_0+c,\xi_1+c\xi_0,\xi_2+c\xi_0^2,\ldots,\xi_n+c\xi_0^n).
\end{equation}
Each $T_c$ is a permutation; explicitly,
\[
T_c^{-1}(y_0,\ldots,y_n)=\bigl(y_0-c,\,y_1-c(y_0-c),\ldots,y_n-c(y_0-c)^n\bigr).
\]
By \eqref{eq:vector-incidence} and $a-t=c$, the unique $\mathscr M_c$-edge incident with $L_\xi$ has point endpoint $P_{T_c(\xi)}$.  Thus, after contracting $\mathscr M_0$, every $\mathscr M_c$ with $c\ne0$ gives the directed arc $\xi\to T_c(\xi)$.  Put $G=\langle T_c:c\in\F_q\rangle\le\operatorname{Sym}(\Omega)$.  Recall that a group action on a set is \emph{regular} if for every two points there is a unique group element sending the first to the second; equivalently, the action is transitive and every point stabilizer is trivial.  Since $|\Omega|=q^{n+1}$, it is enough below to prove that $G$ is transitive and $|G|\le q^{n+1}$.

\begin{lemma}\label{lem:Gorder}
If $1\le n\le q-1$, then $|G|=q^{n+1}$ and $G$ acts regularly on $\Omega$.
\end{lemma}

\begin{proof}
It suffices to prove the two assertions just noted.  Because $G$ is a finite permutation group generated by the $T_c$, every element of $G$ can be represented by a positive word in these generators: each inverse $T_c^{-1}$ is a positive power of $T_c$.
Let $u_1,\ldots,u_m\in\F_q$, put $s_0=0$ and $s_i=u_1+\cdots+u_i$, and define $A_j=\sum_{i=1}^{m}u_i s_{i-1}^{j}$ for $0\le j\le n$.  Immediately before $T_{u_i}$ is applied, the first coordinate is $\xi_0+s_{i-1}$.  Hence $T_{u_m}\cdots T_{u_1}$ sends $\xi_0$ to $\xi_0+A_0$ and, for $1\le j\le n$,
\begin{equation}\label{eq:wordformula}
\xi_j\longmapsto \xi_j+
\sum_{r=0}^{j}\binom{j}{r}\xi_0^rA_{j-r}.
\end{equation}
Thus every element of $G$ is determined by $(A_0,\ldots,A_n)\in\F_q^{n+1}$, giving $|G|\le q^{n+1}$.

For $1\le n\le q-1$, the Wenger graph is connected~\cite{LW26}.  Contracting a perfect matching preserves connectivity of the underlying graph.  Every edge of the contracted graph joins $\xi$ to $T_c(\xi)$ for some $c\ne0$.  Hence the orbit of any $\xi\in\Omega$ under $G$ contains all of $\Omega$: along an undirected path, traversing an edge backwards applies $T_c^{-1}\in G$.  Thus $G$ is transitive and $|G|\ge|\Omega|=q^{n+1}$.  Equality follows.  Since an orbit has size $|G|$, every stabilizer is trivial, so the action is regular.
\end{proof}

For a finite group $\Gamma$ and a subset $S\subseteq\Gamma$, the \emph{directed Cayley graph} $\Cay(\Gamma,S)$ has vertex set $\Gamma$ and arcs $g\to gs$ for $g\in\Gamma$ and $s\in S$.  It is strongly connected exactly when $S$ generates $\Gamma$ as a group.  We use this directed version of Cayley's construction; no inverse-closure assumption on $S$ is needed.

\begin{proposition}\label{prop:Hamilton}
For every prime power $q$ and every $1\le n\le q-1$, the Wenger graph $W_n(q)$ has a Hamilton cycle.
\end{proposition}

\begin{proof}
Let $D$ be the directed graph with vertex set $V(D)=\Omega$ and arc set $A(D)=\{(\xi,T_c(\xi)):\xi\in\Omega,\ c\in\F_q^*\}$.
By Lemma~\ref{lem:Gorder}, $G$ acts regularly on $\Omega$.  Fix $\xi_*\in\Omega$ and identify $g\in G$ with the vertex $g(\xi_*)$.  Since $T_c(g(\xi_*))=(T_cg)(\xi_*)$, the arcs $\xi\to T_c(\xi)$ become $g\to T_cg$.  Thus right multiplication $g\mapsto gh$ preserves all arcs and acts regularly on $V(D)$.  By Sabidussi's regular-action characterization of Cayley graphs~\cite{Sabidussi58}, with the same argument for digraphs, $D$ is a Cayley digraph.  More explicitly, after the inversion map $g\mapsto g^{-1}$ the arcs become $g\to gT_c^{-1}$, so $D\cong\Cay(G,\{T_c^{-1}:c\in\F_q^*\})$.  Indeed, at the contracted vertex $\xi$, the $q-1$ non-$\mathscr M_0$ edges
incident with $L_\xi$ give the outgoing arcs $\xi\to T_c(\xi)$, while the $q-1$ non-$\mathscr M_0$ edges incident with $P_\xi$ give the incoming arcs. The underlying undirected graph of $D$ is exactly the graph obtained from $W_n(q)$ by contracting all edges of the perfect matching $\mathscr M_0$, and hence it is connected.  Therefore $\{T_c:c\in\F_q^*\}$ generates $G$, and the Cayley digraph is strongly connected (in a finite group, inverses are positive powers of the corresponding elements).
Moreover $|G|=q^{n+1}=p^{e(n+1)}$ is a prime power.  Witte proved that every nontrivial connected Cayley digraph of prime-power order has a directed Hamilton circuit~\cite{Witte86}.  Let
\[
\xi^{(0)}\to\xi^{(1)}\to\cdots\to\xi^{(N-1)}\to\xi^{(0)},
\qquad N=q^{n+1},
\]
be such a circuit.

For each $i$, the edge $P_{\xi^{(i)}}L_{\xi^{(i)}}$ belongs to $\mathscr M_0$, and the arc $\xi^{(i)}\to\xi^{(i+1)}$ corresponds to an original Wenger edge from $L_{\xi^{(i)}}$ to $P_{\xi^{(i+1)}}$.  Hence
\[
P_{\xi^{(0)}}L_{\xi^{(0)}}P_{\xi^{(1)}}L_{\xi^{(1)}}\cdots
P_{\xi^{(N-1)}}L_{\xi^{(N-1)}}P_{\xi^{(0)}}
\]
is a Hamilton cycle of $W_n(q)$.
\end{proof}

By edge-transitivity, the Hamilton cycle in Proposition~\ref{prop:Hamilton} may be chosen through any prescribed edge.

This proves the Hamilton assertion of Theorem~\ref{thm:general}.

Combining Proposition~\ref{prop:Hamilton} with the exact boundary identification gives an unconditional saturated Hamming cycle at the dimension $d=q$.

\begin{corollary}\label{cor:boundary-saturation}
For every prime power $q\ge3$, the Hamming graph $H_q(q)$ has a line-rainbow Hamilton cycle of length $q^q$ using every coordinate line exactly once.
\end{corollary}

\begin{proof}
By Proposition~\ref{prop:boundary-iso}, $W_{q-1}(q)\cong\cI_q(q)$, and Proposition~\ref{prop:Hamilton} gives a Hamilton cycle in $\cI_q(q)$.  Such a cycle alternates through every point vertex $\bm x\in\F_q^q$ and every coordinate-line vertex $L_i(\bm x)$ exactly once.  Hence, by the incidence definition, consecutive point vertices are adjacent in $H_q(q)$ on the intervening coordinate line.  Reading the point vertices in cyclic order therefore gives a simple line-rainbow cycle of length $q^q$ that uses every coordinate line exactly once.
The automorphism group of $H_q(q)$ generated by coordinate permutations and independent permutations of the alphabet in each coordinate is edge-transitive and preserves coordinate lines, so the cycle can be moved to contain any prescribed Hamming edge.
\end{proof}

\section{Proof of Theorem~\ref{thm:large-field}}\label{sec:bridge}
\subsection{A switching bridge}

The continuous short-cycle interval from Section~\ref{sec:basic} does not yet reach the spectral range used below.  We bridge the gap by a switching construction in the incidence model $W'_n(q)\cong W_n(q)$ of Lemma~\ref{lem:moment}.  The idea is to merge selected components of a structured $2$-factor and then use unused neighboring components to make independent one-step detours.

For a row vector $\bm x=(x_1,\ldots,x_{n+1})\in\F_q^{n+1}$, put $\pi(\bm x)=x_1$ and $U=\ker\pi$.
Thus $U=\{(0,x_2,\ldots,x_{n+1}):x_i\in\F_q\}$.  Recall $\vnu(t)=(1,t,\ldots,t^n)$. We write $[\bm x]$ for the line-side vertex of $W'_n(q)$ with coordinate vector $\bm x$; thus $[\bm x]$ and the earlier $[\ell]$ denote the same type of vertex. We call $\pi(\bm x)$ the \emph{level} of $[\bm x]$. An affine-line vertex $\mathcal L$ is adjacent to $[\bm x]$ exactly when $\bm x\in\mathcal L$.

The basic operation below is a $2$-switch: two edges lying in different cycles of an auxiliary $2$-factor are deleted and their four endpoints are cross-paired.  If the new intersection points are unused, the two cycles merge without changing their total half-length.  The auxiliary matchings and the exact intersection formula are given in the proof.

\begin{lemma}\label{lem:bridge-interval}
Let $n\ge2$, put $m=\lfloor p/2\rfloor$, $\Delta=2m-2$ (so $0\le\Delta<p$), and $T=mp^{en-2}$.  Suppose $q>2n(e+1)^2$, $n+3\le r\le q-2en-4$, and $1\le t\le T$.  Then $W_n(q)$ contains a simple cycle of every half-length in
\[
I_{r,t}=[rpt,(r+1)pt-\Delta]_{\mathbb Z}.
\]
Moreover, $pT=(m/p)q^n\ge q^n/3$.
\end{lemma}

\begin{proof}
Choose distinct $\tau_1,\ldots,\tau_r\in\F_q$, put $\bm u_i=\vnu(\tau_i)$ and $\bm h_i=\bm u_i-\bm u_{i+1}$ with cyclic indices, and set $g=r-1$.  Since the first coordinate of every $\bm u_i$ is $1$, we have $\bm h_i\in U$.  The vectors $\bm h_1,\ldots,\bm h_n$ form an $\F_q$-basis of $U$: a linear relation among them gives one among the $n+1$ distinct moment vectors $\bm u_1,\ldots,\bm u_{n+1}$, whose Vandermonde determinant is nonzero.  Similarly, the three distinct vectors $\bm u_{r-1},\bm u_r,\bm u_1$ show that $\bm h_g$ and $\bm h_r$ are linearly independent.

\smallskip
\noindent\emph{Levels and the initial $2$-factor.}
Choose an $\F_p$-basis $\beta_1=1,\beta_2,\ldots,\beta_e$ of $\F_q$, and put $S=\{0,\pm\beta_1,\ldots,\pm\beta_e\}$ and $Z=\{-2,-1,0,1,2\}\subseteq\F_p$.  Since $|S-S|\le2e^2+2e+1$ and $|Z-S|\le10e-3$, the hypothesis $q>2n(e+1)^2$ allows us to choose $c_1,\ldots,c_n$ successively so that the packets $c_i+S$ are pairwise disjoint and avoid $Z$. Indeed, after $c_1,\ldots,c_{j-1}$ have been chosen, it is enough to
avoid $(Z-S)\cup\bigcup_{i<j}\bigl(c_i+(S-S)\bigr)$,
which has fewer than $2j(e+1)^2\le 2n(e+1)^2<q$ elements.

Since $r\ge n+3$, the indices $g-1$ and $g$ are larger than $n$.  Set $c_{g-1}=-1$, $c_g=0$, and $\mathcal D=Z\cup\bigcup_{i=1}^n(c_i+S)$.  Choose all still undefined $c_j$, except $c_r$, distinctly outside $\mathcal D$.  For the last choice, at most $|\mathcal D|+(r-n-3)\le r+2en+2\le q-2$ values are forbidden, so at least two choices remain.  Put $\bm v=\sum_{i=1}^r c_i\bm h_i$.  As $c_r$ varies, at most one remaining choice can satisfy $\bm v\in\F_q\bm h_g$, since otherwise $\bm h_r\in\F_q\bm h_g$.  We therefore choose $c_r$ so that $\bm v\notin\F_q\bm h_g$; in particular, $\bm v\ne0$.  All $c_i$ are distinct.

For $1\le i\le r$, let $\mathscr A_i$ be the set of affine-line vertices with direction $\bm u_i$, and write $\mathcal L_i(\bm y)=\bm y+\F_q\bm u_i$.  Since $\pi(\bm u_i)=1$, every line $\mathcal L_i(\bm y)$ meets $U$ in exactly one point: the equation $\pi(\bm y+s\bm u_i)=0$ has the unique solution $s=-\pi(\bm y)$.  We therefore parametrize every $\mathscr A_i$ by this intersection point.

For each $\bm x$ with $\pi(\bm x)=c_i$, the unique lines of directions $\bm u_i$ and $\bm u_{i+1}$ through $\bm x$ give the $2$-path
$\mathcal L_i(\bm x)\sim[\bm x]\sim\mathcal L_{i+1}(\bm x)$
in $W'_n(q)$.  Replace this $2$-path temporarily by an auxiliary edge labeled $\bm x$.  These edges form a perfect matching $F_i$ between $\mathscr A_i$ and $\mathscr A_{i+1}$, and hence $\mathscr F=F_1\cup\cdots\cup F_r$ is a $2$-factor.

If $\mathcal L_i(\bm a)$ meets $U$ at $\bm a$, then its point on level $c_i$ is $\bm a+c_i\bm u_i$.  The $\bm u_{i+1}$-line through this point meets $U$ at $\bm a+c_i\bm h_i$.  Thus the $F_i$-edge labeled $\bm a+c_i\bm u_i$ joins $\mathcal L_i(\bm a)$ to $\mathcal L_{i+1}(\bm a+c_i\bm h_i)$.  Consequently one complete round in $\mathscr F$ has the form
\[
\mathcal L_1(\bm a)\xrightarrow{F_1}\mathcal L_2(\bm a+c_1\bm h_1)\xrightarrow{F_2}\cdots\xrightarrow{F_r}\mathcal L_1(\bm a+\bm v).
\]
Since $\bm v\ne0$ has additive order $p$, every component of $\mathscr F$ has $rp$ auxiliary edges, and the components are indexed by $Q=U/\F_p\bm v$.

More precisely, before traversing $F_i$ in the $j$th round, the current line meets $U$ at $\bm a+j\bm v+\sum_{\ell=1}^{i-1}c_\ell\bm h_\ell$.  Hence its $F_i$-label is
\begin{equation}\label{eq:bridge-labels}
\bm a+\bm z_i+j\bm v,\qquad
\bm z_i:=\sum_{\ell=1}^{i-1}c_\ell\bm h_\ell+c_i\bm u_i
=c_1\bm u_1+\sum_{\ell=2}^{i}(c_\ell-c_{\ell-1})\bm u_\ell,
\quad j\in\F_p.
\end{equation}

We shall merge components by the following \emph{$2$-switch}.  If $\bm x$ labels an $F_i$-edge, then $\bm x+\lambda\bm h_i$ has the same first coordinate $c_i$, since $\bm h_i\in U$, and hence also labels an $F_i$-edge.  For $\bm y=\bm x+\lambda\bm h_i$, cross-pairing the two auxiliary edges labeled $\bm x$ and $\bm y$ replaces their middle point labels by
\begin{equation}\label{eq:bridge-switch}
(\bm x,\bm x+\lambda\bm h_i)
\quad\longmapsto\quad
(\bm x+\lambda\bm u_i,\ \bm x-\lambda\bm u_{i+1}).
\end{equation}
Indeed, $\bm x+\lambda\bm u_i=\bm y+\lambda\bm u_{i+1}$ and $\bm x-\lambda\bm u_{i+1}=\bm y-\lambda\bm u_i$.  Thus the two new $2$-paths cross-pair the four original affine-line vertices.  If the two auxiliary edges lie in different cycles and the new point vertices are unused, the switch merges the two cycles without changing their total half-length.

\smallskip
\noindent\emph{Selecting and joining components.}
Let $\bm\delta=-\bm h_g+\F_p\bm v\in Q$.  This element is nonzero because $\bm v\notin\F_q\bm h_g$.  Since $\bm h_1,\ldots,\bm h_n$ is an $\F_q$-basis of $U$ and $\beta_1,\ldots,\beta_e$ is an $\F_p$-basis of $\F_q$, the vectors $\beta_s\bm h_i$ span $U$ over $\F_p$, and their images span $Q$.  Extend $\bm\delta$ to an $\F_p$-basis $\bm\delta,\bm b_2,\ldots,\bm b_{en-1}$ of $Q$, choosing each $\bm b_j$ as the image of some $\beta_s\bm h_i$ with $i\le n$, and put
\begin{equation}\label{eq:Abridge}
\mathcal A=\left\{2s\bm\delta+\sum_{j=2}^{en-1}x_j\bm b_j:0\le s<m,\ x_j\in\F_p\right\}.
\end{equation}
Then $|\mathcal A|=mp^{en-2}=T$, and $\mathcal A\cap(\mathcal A+\bm\delta)=\varnothing$: for odd $p$ their $\bm\delta$-coordinates are respectively $0,2,\ldots,p-3$ and $1,3,\ldots,p-2$, while for $p=2$ they are $0$ and $1$.

Identify $\alpha\in\mathcal A$ with the corresponding component $\mathcal C_\alpha$ of $\mathscr F$.  In each fixed-$s$ slice of \eqref{eq:Abridge},
take the standard reflected (serpentine) grid Hamilton path in the coordinates $\bm b_2,\ldots,\bm b_{en-1}$, and traverse consecutive slices in opposite directions. This gives a Hamilton path $\mathcal C_{\alpha_1},\ldots,\mathcal C_{\alpha_T}$ in which each step $\alpha_{j+1}-\alpha_j$ is either $\pm\bm b_\ell$ or $2\bm\delta$.

Suppose first that $\alpha_{j+1}-\alpha_j$ is the image of $\lambda\bm h_i$, where $i\le n$ and $\lambda=\pm\beta_s$.  Choose representatives $\bm a,\bm b\in U$ with $\bm b-\bm a=\lambda\bm h_i+\kappa\bm v$ for some $\kappa\in\F_p$.  By \eqref{eq:bridge-labels}, for every $\ell\in\F_p$ the two $F_i$-labels
$\bm x=\bm a+\bm z_i+\ell\bm v$,
$\bm y=\bm b+\bm z_i+(\ell-\kappa)\bm v$
satisfy $\bm y=\bm x+\lambda\bm h_i$.  Thus there are exactly $p$ aligned choices for the switch \eqref{eq:bridge-switch}.  Similarly, since $2\bm\delta=-2\bm h_g+\F_p\bm v$, an inter-slice step is realized by a switch in $F_g$ with $\lambda=-2$; such a step occurs only when $m>1$, hence $p\ge5$.

By \eqref{eq:bridge-switch}, an $F_i$-switch with parameter $\lambda$ creates two point labels on
levels $c_i\pm\lambda$. For ordinary switches, these levels belong to $c_i+\{\pm\beta_s\}\subseteq c_i+S$.
The packets $c_i+S$ are pairwise disjoint and avoid $Z$, while all original levels $c_j$ with $j>n$ lie outside their union.
Moreover, the sets $\{\pm\beta_s\}$ are pairwise disjoint for distinct $s$, since the $\beta_s$ form an $\F_p$-basis.
Inter-slice switches occur only when $p\ge5$ and use levels $\pm2\subseteq Z$, which contain no
original level.
Thus no switch creates a point on an original level. Moreover, ordinary switches corresponding to distinct pairs $(i,s)$ use disjoint levels, which are also disjoint from those used by inter-slice switches.

For a fixed $F_i$, each new point determines the unique affine lines through it with directions
$\bm u_i$ and $\bm u_{i+1}$, and hence the two original $F_i$-edges involved in the switch.
The two new points of a single switch are distinct, as they lie on different $\bm u_i$-lines.
Consequently, no new point is reused unless an original edge is switched twice.


Process the Hamilton path in order.  When $\mathcal C_{\alpha_j}$ is joined to $\mathcal C_{\alpha_{j+1}}$, at most one of the $p$ aligned choices is unavailable, namely the choice using the edge of $\mathcal C_{\alpha_j}$ already used in the preceding switch.  Since $p\ge2$, a fresh choice remains.  Hence
\[
\mathcal C_{\alpha_1}\sqcup\mathcal C_{\alpha_2}\xrightarrow{\rm switch}\mathcal C_{1,2}\sqcup\mathcal C_{\alpha_3}\xrightarrow{\rm switch}\cdots\xrightarrow{\rm switch}\mathcal C_{1,\ldots,t}.
\]
Thus the first $t$ components merge into one auxiliary cycle.  Each component has half-length $rp$ and a switch preserves total half-length, so restoring each auxiliary edge as its $2$-path gives a simple cycle $C$ in $W'_n(q)\cong W_n(q)$ of half-length $rpt$.

Among these $t$ components there are $pt$ original $F_g$-edges.  Only inter-slice switches use $F_g$, and there are at most $m-1$ of them; each removes two such edges.  Hence at least $pt-2(m-1)=pt-\Delta$ $F_g$-edges remain intact.

\smallskip
\noindent\emph{Independent detours.}
Let $\bm B$ label an intact $F_g$-edge, and denote its affine-line endpoints by $\mathcal L=\mathcal L_g(\bm B)$ and
$\mathcal M=\mathcal L_{g+1}(\bm B)$.  Since ordinary switches use only $F_i$ with $i\le n$, while inter-slice switches use $F_g$, the
matching $F_{g-1}$ is never switched, as $g-1>n$.  Since $c_{g-1}=-1$ and $c_g=0$, the preceding $F_{g-1}$-edge has label $\bm A=\bm B-\bm u_g$.  Thus $C$ contains the segment $[\bm A]\sim\mathcal L\sim[\bm B]\sim\mathcal M$.

Put $\bm D=\bm B-\bm h_g=\bm A+\bm u_{g+1}$, $\bm E=\bm B+\bm u_{g+1}=\bm D+\bm u_g$, $O=\bm A+\F_q\bm u_{g+1}$, and $N'=\bm D+\F_q\bm u_g$.  Then $\bm A,\bm D\in O$, $\bm D,\bm E\in N'$, and $\bm B,\bm E\in\mathcal M$, so we may make the detour
\begin{equation}\label{eq:detour}
[\bm A]\sim\mathcal L\sim[\bm B]\sim\mathcal M
\quad\longmapsto\quad
[\bm A]\sim O\sim[\bm D]\sim N'\sim[\bm E]\sim\mathcal M.
\end{equation}
The old segment has three edges and the new one has five, so the half-length increases by exactly one.

If the original $F_g$-edge belongs to the component indexed by $\bm a+\F_p\bm v\in\mathcal A$, then \eqref{eq:bridge-labels} shows that replacing $\bm B$ by $\bm D=\bm B-\bm h_g$ changes the component index by $-\bm h_g+\F_p\bm v=\bm\delta$.  Hence the $F_g$-edge labeled $\bm D$ belongs to the unused component indexed by $\bm a+\bm\delta$, because $\mathcal A\cap(\mathcal A+\bm\delta)=\varnothing$.  Its affine-line endpoints $O$ and $N'$ are therefore absent from $C$.  Also $\pi(\bm D)=0$, and no switch creates a point on level $0=c_g$, so $[\bm D]$ is absent from $C$.

Finally, $\pi(\bm E)=1$.  If $p$ is odd, level $1$ is reserved and is used neither by the original factor nor by a switch.  If $p=2$, then $\bm E=\bm D-\bm u_g$ is the $F_{g-1}$-label in the same unused component.  Thus $[\bm E]$ is absent from $C$ in either case.

Distinct intact $F_g$-edges give distinct $\bm D$ and $\bm E$.  Moreover, for either fixed direction $\bm u_g$ or $\bm u_{g+1}$, an affine line is determined by its unique intersection with $U$; for the new lines in \eqref{eq:detour} this intersection is $\bm D$.  Hence these detours are pairwise vertex-disjoint and may be performed independently.  Choosing any $s$ of them, $0\le s\le pt-\Delta$, gives a simple cycle of half-length $rpt+s$.  Therefore every half-length in $[rpt,(r+1)pt-\Delta]_{\mathbb Z}$ occurs.

Finally, $pT=mp^{en-1}=(m/p)q^n\ge q^n/3$, since $m=\lfloor p/2\rfloor$ gives $m/p\ge1/3$.
\end{proof}
For $n=1$ the construction can be arranged more simply, with all $F_g$-edges left available for detours.

\begin{lemma}\label{lem:bridge-n1}
Let $q=p^e$ with $e\ge2$, put $m=\lfloor p/2\rfloor$ and $T=mp^{e-2}$.  If $q>4(e+2)^2$, $4\le r\le q-p-2e-3$, and $1\le t\le T$, then $W_1(q)$ contains a simple cycle of every half-length in $[rpt,(r+1)pt]_{\mathbb Z}$.  Moreover, $pT\ge q/3$.
\end{lemma}

\begin{proof}
Work in $W'_1(q)$.  Choose an $\F_p$-basis $\beta_1=1,\beta_2,\ldots,\beta_e$ of $\F_q$, set $g=r-1$, and choose distinct directions with $\tau_1=0$, $\tau_2=1$, $\tau_g=a$, and $\tau_r=a-1$ for some $a\notin\{0,1,2\}$.  Then, for $\bm u_i=\vnu(\tau_i)$ and $\bm h_i=\bm u_i-\bm u_{i+1}$, we have $\bm h_g=-\bm h_1$.

Set $S=\{0,\pm2,\pm\beta_1,\ldots,\pm\beta_e\}$ and $Z=\{-1,0,1\}$.  Since $|Z-S|\le3(2e+3)<4(e+2)^2<q$, we may choose $c_1$ with $(c_1+S)\cap Z=\varnothing$.  Put $c_{g-1}=-1$ and $c_g=0$, and choose all other $c_i$, except $c_r$, distinctly outside $Z\cup(c_1+S)$.  When $c_r$ is chosen, at most $r+2e+2\le q-p-1$ values are forbidden, so at least $p+1$ choices remain.  The map $c_r\mapsto\bm v=\sum_{i=1}^r c_i\bm h_i$ is injective, whereas $\F_p\bm h_g$ has $p$ elements; choose $c_r$ so that $\bm v\notin\F_p\bm h_g$.  Then $\bm\delta=-\bm h_g+\F_p\bm v=\bm h_1+\F_p\bm v$ is nonzero in $Q=U/\F_p\bm v$, where $\dim_{\F_p}Q=e-1$.

Construct the matchings $F_i$ exactly as in the proof of Lemma~\ref{lem:bridge-interval}.  Their components have half-length $rp$ and are indexed by $Q$.  Since the images of $\beta_a\bm h_1$ span $Q$, extend $\bm\delta$ to a basis $\bm\delta,\bm b_2,\ldots,\bm b_{e-1}$ using such images and put
\[
\mathcal A=\left\{2j\bm\delta+\sum_{a=2}^{e-1}x_a\bm b_a:
0\le j<m,\ x_a\in\F_p\right\}.
\]
Then $|\mathcal A|=T$ and $\mathcal A\cap(\mathcal A+\bm\delta)=\varnothing$.  A reflected grid Hamilton path on $\mathcal A$ has steps $\pm\bm b_a$ and $2\bm\delta$.  After aligning representatives, all these steps are realized by the switch \eqref{eq:bridge-switch} in $F_1$, with $\lambda=\pm\beta_j$ or $\lambda=2$.  The packet $c_1+S$ separates all new switch levels from the original levels and from $-1,0,1$.  As in Lemma~\ref{lem:bridge-interval}, each step has $p$ aligned choices, while the preceding switch can rule out at most one of them.  Hence the switches may be chosen without reusing an $F_1$-edge, and the first $t$ selected components merge to a simple cycle of half-length $rpt$.

Since all switches use $F_1$ and $g\ge3$, every one of the $pt$ selected $F_g$-edges remains intact.  For each such edge use the detour \eqref{eq:detour}.  The translated component indexed by $\bm a+\bm\delta$ is unused because $\mathcal A\cap(\mathcal A+\bm\delta)=\varnothing$, so the new vertices are absent from the cycle.  Distinct intact $F_g$-edges give disjoint segments, and the same uniqueness-of-intersection argument used above shows that their new affine lines are distinct.  Thus the $pt$ detours are pairwise disjoint and may be chosen independently.  They increase the half-length by any integer from $0$ to $pt$, giving $[rpt,(r+1)pt]_{\mathbb Z}$.  Finally, $pT=(m/p)q\ge q/3$.
\end{proof}

The following elementary overlap argument turns the bridge intervals into one continuous range.

\begin{corollary}\label{cor:bridge}
Let $r_0\le R$, $0\le\Delta<p$, and $T\ge R+2$.  Suppose that, for every $r_0\le r\le R$ and $1\le t\le T$, the graph contains cycles of every half-length in $I_{r,t}=[rpt,(r+1)pt-\Delta]_{\mathbb Z}$.  If it also contains every half-length $4\le k\le K_0$, $k\ne5$, where $K_0\ge r_0(r_0+1)p$, then it contains every half-length $4\le k\le(R+1)pT-\Delta$, $k\ne5$.
\end{corollary}

\begin{proof}
For fixed $r$ and $t\ge r+1$, the intervals $I_{r,t}$ and $I_{r,t+1}$ overlap because $(r+1)pt-\Delta-rp(t+1)=(t-r)p-\Delta>0$.  Hence $I_{r,r+1},\ldots,I_{r,T}$ form $J_r=[r(r+1)p,(r+1)pT-\Delta]_{\mathbb Z}$.  For $r_0\le r<R$, the intervals $J_r$ and $J_{r+1}$ overlap since $(r+1)pT-\Delta-(r+1)(r+2)p=(r+1)p(T-r-2)-\Delta>0$.  Finally, $K_0\ge r_0(r_0+1)p$ joins the initial range to $J_{r_0}$.  This proves the claim.
\end{proof}

\subsection{Long cycles from the spectrum}\label{sec:long}

We first record the two published results used in this subsection.  The first controls the norm of a random submatrix.  For $I\subseteq[N]$, let $P_I$ denote the diagonal coordinate projection onto $I$.

\begin{lemma}[Ferber--Han--Mao--Vershynin~\cite{FHMV25}, Theorem~6.3]\label{lem:FHMV}
Let $A$ be an $N\times N$ matrix, and let $I,I'\subseteq[N]$ be independent random subsets obtained by retaining each element with probability $\sigma\in(0,1)$.  Let $t\ge2$ and put $s=\max\{t,2\log N\}$.  Then
\[
\bigl(\mathbb E\|P_IAP_{I'}\|^t\bigr)^{1/t}
\le \sigma\|A\|
 +3\sqrt{s\sigma}\bigl(\|A\|_{1\to2}+\|A^{\mathsf T}\|_{1\to2}\bigr)
 +8s\|A\|_\infty.
\]
Here $\|A\|$ is the Euclidean operator norm, $\|A\|_{1\to2}$ is the maximum Euclidean norm of a column of $A$, and $\|A\|_\infty=\max_{i,j}|a_{ij}|$ is the maximum absolute entry for $A=(a_{ij})$.
\end{lemma}

The second input is the bipartite Hamiltonicity criterion that we need.  We record only the existence consequence of the stronger asymptotic counting theorem.

\begin{lemma}[Byrne--Tait~\cite{BT24}, Theorem~7]\label{lem:BT}
Let $G$ be an $r$-regular bipartite graph on $h$ vertices, with adjacency eigenvalues $r=\lambda_1\ge\lambda_2\ge\cdots\ge\lambda_h=-r$.  Suppose that $\Lambda>0$ and $\lambda_i\le\Lambda$ for every $i\ne1$.  If, for some fixed $\delta>0$,
\[
\frac r\Lambda\ge(\log h)^{1+\delta}
\quad\text{and}\quad
\log r\,\log\frac r\Lambda\gg\log h,
\]
then $G$ has a Hamilton cycle for all sufficiently large $h$.
\end{lemma}

We do not optimize the exponents in the following lemma.

\begin{lemma}\label{lem:long}
For every $\varepsilon>0$ there exists $N_0=N_0(\varepsilon)$ with the following property.  Let $G$ be a $D$-regular bipartite graph with parts $X,Y$ of size $N\ge N_0$, and let $\lambda_2(G)$ be the second-largest adjacency eigenvalue in the ordinary decreasing order.  Let $1\le k\le N$, put $\rho=k/N$ and $d=\rho D$.  If
$d\ge N^\varepsilon$ and  $\lambda_2(G)\le DN^{-\varepsilon}$,
then $G$ contains a simple $2k$-cycle.
\end{lemma}

\begin{proof}
We first find balanced $k$-subsets on which both the degrees and the nonprincipal norm are controlled.  We then extract a regular spanning subgraph and apply Lemma~\ref{lem:BT}.

If $k=N$, put $\lambda=\max\{1,\lambda_2(G)\}$.  The hypotheses give $D\ge N^\varepsilon$ and $D/\lambda\ge N^\varepsilon$.  Hence, for sufficiently large $N$, $D/\lambda\ge(\log(2N))^2$ and $\log D\,\log(D/\lambda)\gg\log(2N)$.  Lemma~\ref{lem:BT}, applied with $h=2N$, $r=D$, $\Lambda=\lambda$ and $\delta=1$, shows that $G$ is Hamiltonian.  We may therefore assume $k<N$.

Let $B$ be the $N\times N$ biadjacency matrix of $G$, let $J_N$ be the $N\times N$ all-ones matrix, and put $B_0=B-(D/N)J_N$.  If $G$ were disconnected, the eigenvalue $D$ would have multiplicity at least two, contrary to $\lambda_2(G)<D$.  Hence $G$ is connected.  Since $G$ is bipartite and $D$-regular, the positive nontrivial adjacency eigenvalues are the nonprincipal singular values of $B$, and therefore $\|B_0\|=\lambda_2(G)$.  Moreover, each column of $B_0$ has squared Euclidean norm $D-D^2/N\le D$, and the same holds for the rows.  Thus $\|B_0\|_{1\to2},\|B_0^{\mathsf T}\|_{1\to2}\le\sqrt D$ and $\|B_0\|_\infty\le1$, where $\|\cdot\|_{1\to2}$ is the maximum Euclidean norm of a column and $\|\cdot\|_\infty$ is the maximum absolute entry.

Choose independently random subsets $X_0\subseteq X$ and $Y_0\subseteq Y$, taking each vertex with probability $\rho$.  For subsets $U\subseteq X$ and $V\subseteq Y$, write $B_0[U,V]$ for the corresponding submatrix.  Apply Lemma~\ref{lem:FHMV} with $\sigma=\rho$ and $t=8\log N$.  Since then $s=8\log N$, the preceding norm bounds give
\[
\bigl(\mathbb E\|B_0[X_0,Y_0]\|^t\bigr)^{1/t}
\le C\bigl(\rho\lambda_2(G)+\sqrt{d\log N}+\log N\bigr)
\]
for an absolute constant $C$.  Markov's inequality, after changing $C$, therefore gives with probability at least $1-O(N^{-4})$
\begin{equation}\label{eq:random-submatrix}
\|B_0[X_0,Y_0]\|
\le C\bigl(\rho\lambda_2(G)+\sqrt{d\log N}+\log N\bigr).
\end{equation}
Write $N_G(v)$ for the neighborhood of $v$ in $G$. For every fixed vertex the number of selected neighbours is binomial with mean $d$.  Chernoff's inequality and a union bound over the $2N$ vertices therefore give, with the same probability after enlarging $C$,
\begin{equation}\label{eq:random-degrees}
|N_G(v)\cap Y_0|=d\pm C\sqrt{d\log N}\quad(v\in X),
\qquad
|N_G(v)\cap X_0|=d\pm C\sqrt{d\log N}\quad(v\in Y).
\end{equation}

Since $\rho=k/N$ and $k<N$, the integer $k$ is a mode of $\operatorname{Bin}(N,\rho)$.  Hence, using the independence of $X_0$ and $Y_0$, $\Pr(|X_0|=|Y_0|=k)\ge(N+1)^{-2}$.  This is larger than the failure probability in \eqref{eq:random-submatrix}--\eqref{eq:random-degrees} for large $N$.  Thus there exist $k$-subsets $X'\subseteq X$ and $Y'\subseteq Y$ for which both estimates hold.  Let $H=G[X',Y']$, let $B_H$ be its $k\times k$ biadjacency matrix, and let $J_k$ be the $k\times k$ all-ones matrix.  Since $d/k=D/N$, we have $B_H-\frac dkJ_k=B_0[X',Y']$.  Consequently every vertex of $H$ has degree $d\pm\eta$ and
\begin{equation}\label{eq:H-discrepancy}
\left\|B_H-\frac dkJ_k\right\|\le\mu,
\end{equation}
where $\eta=C\sqrt{d\log N}$ and $\mu=C\bigl(\rho\lambda_2(G)+\sqrt{d\log N}+\log N\bigr)$.  Put $E=\eta+\mu$.  Since $\rho\lambda_2(G)\le dN^{-\varepsilon}$ and $d\ge N^\varepsilon$, for sufficiently large $N$ we have $\sqrt{d\log N}\le dN^{-\varepsilon/3}$ and $\log N\le dN^{-\varepsilon/2}$.  After enlarging $N_0$ if necessary, it follows that
\begin{equation}\label{eq:Esmall}
E\le dN^{-c},
\qquad c=\varepsilon/4.
\end{equation}
For $A\subseteq X'$ and $C\subseteq Y'$, let $e_H(A,C)$ be the number of edges of $H$ between $A$ and $C$.  Taking indicator vectors in \eqref{eq:H-discrepancy} gives
\begin{equation}\label{eq:H-mixing}
\left|e_H(A,C)-\frac dk|A||C|\right|
\le\mu\sqrt{|A||C|}.
\end{equation}

We next regularize $H$.  Put $r=\lfloor d-10E\rfloor$; by \eqref{eq:Esmall}, $r\ge d/2$ for large $N$.  Applying Ore's bipartite $f$-factor theorem~\cite{Ore57} to the constant function $f\equiv r$, it is enough to verify
\begin{equation}\label{eq:Ore-check}
e_H(S,T)\ge r(|S|+|T|-k)
\end{equation}
for all $S\subseteq X'$ and $T\subseteq Y'$.  The assertion is trivial when $|S|+|T|\le k$.  Otherwise write $a=k-|S|$, $b=k-|T|$ and $m=|S|+|T|-k$, so that $a+b+m=k$.  By symmetry assume $a\le b$; then $|T|=a+m$.  Since $e_H(S,T)=\sum_{v\in T}d_H(v)-e_H(X'\setminus S,T)$, the degree estimate and \eqref{eq:H-mixing} give
\begin{align*}
e_H(S,T)
&\ge (d-\eta)(a+m)-\frac d k a(a+m)-\mu\sqrt{a(a+m)}\\
&=dm+\frac{dab}{k}-\eta(a+m)-\mu\sqrt{a(a+m)}.
\end{align*}
If $a\le m$, the two error terms are at most $4Em$, and hence $e_H(S,T)\ge(d-4E)m\ge rm$.  If $a>m$, then $a\le b$ and $a+b+m=k$ imply $b>k/3$, while $a+m<2a$.  Thus $dab/k>da/3$, whereas the two error terms are at most $4Ea$.  By \eqref{eq:Esmall}, $4E<d/3$ for large $N$, so again $e_H(S,T)\ge dm\ge rm$.  This proves \eqref{eq:Ore-check}, and hence $H$ contains an $r$-regular spanning subgraph $R$.

Let $C_0=H\setminus R$.  Its maximum degree is $O(E)$, because every degree of $H$ is $d\pm\eta$ and $d-r=O(E)$.  If $B_{C_0}=(b_{ij})$ is its biadjacency matrix, then its row and column sums are all $O(E)$.  Since $b_{ij}\ge0$, the row--column sum bound for the operator norm gives
\[
\|B_{C_0}\|^2\le\Bigl(\max_i\sum_j b_{ij}\Bigr)\Bigl(\max_j\sum_i b_{ij}\Bigr)=O(E^2),
\]
so $\|B_{C_0}\|=O(E)$.  Writing $B_R$ for the biadjacency matrix of $R$ and using $\|J_k/k\|=1$, we obtain
\[
\left\|B_R-\frac r kJ_k\right\|=\left\|\left(B_H-\frac d kJ_k\right)-B_{C_0}+\frac{d-r}{k}J_k\right\|
\le
\left\|B_H-\frac d kJ_k\right\|+\|B_{C_0}\|+|d-r|
=O(E).
\]
Set $\theta=\max\!\left\{1,\left\|B_R-\frac r kJ_k\right\|\right\}$.  Since $R$ is $r$-regular, every positive adjacency eigenvalue of $R$ other than the principal eigenvalue $r$ is bounded above by $\theta$.  From \eqref{eq:Esmall}, $r\ge d/2$ and $\theta\le\max\{1,C E\}$ for some absolute $C$.  Since $d\ge N^\varepsilon$, there is therefore a constant $c'=c'(\varepsilon)>0$ such that $r/\theta\ge N^{c'}$.  The graph $R$ has $2k$ vertices.  Since $k\le N$, for all sufficiently large $N$ we have $\log r\ge(\varepsilon/2)\log N$ and $\log(r/\theta)\ge(c'/2)\log N$, whereas $\log(2k)=O(\log N)$.  Hence $r/\theta\ge(\log(2k))^2$ and $\log r\,\log(r/\theta)\gg\log(2k)$.  Thus Lemma~\ref{lem:BT} applies to $R$ with $h=2k$, $\Lambda=\theta$ and, for instance, $\delta=1$.  Hence $R$ has a Hamilton cycle, which is a simple $2k$-cycle in $G$.
\end{proof}

For Wenger graphs the hypotheses of Lemma~\ref{lem:long} have a particularly simple form.

\begin{corollary}\label{cor:Wenger-long}
Let $n\ge1$ be fixed.  For all sufficiently large prime powers $q$, the graph $W_n(q)$ contains a simple $2k$-cycle whenever $q^{n+1/2}\le k\le q^{n+1}$.
\end{corollary}

\begin{proof}
The graph $W_n(q)$ is $q$-regular and has $N=q^{n+1}$ vertices in each part.  Cioab\u a, Lazebnik and Li determined its spectrum; in the connected range $\lambda_2(W_n(q))=\sqrt{nq}$~\cite{CLL14}.  Take $\varepsilon=1/(4(n+1))$.  If $k\ge q^{n+1/2}$, then $d=k/q^n\ge\sqrt q\ge N^\varepsilon$.  Moreover, for fixed $n$ and sufficiently large $q$, $\sqrt{nq}\le q^{3/4}=qN^{-\varepsilon}$.  Lemma~\ref{lem:long} therefore applies.
\end{proof}

\subsection{Completion of the proof}\label{sec:completion}

We now combine the short range, the switching bridge, and the spectral long range.

\begin{proof}[Proof of Theorem~\ref{thm:large-field}]
Fix $n\ge1$, and put $m=\lfloor p/2\rfloor$ and $\Delta=2m-2$.

First suppose $n\ge2$.  Set $R=\lceil3\sqrt q\rceil$.  Since $e\le\log_2q$, for all sufficiently large $q$ we have $q>2n(e+1)^2$ and $n+3\le R\le q-2en-4$.  Put $T=mp^{en-2}$.  By Lemma~\ref{lem:bridge-interval}, $pT\ge q^n/3$, so $T\ge q^{n-1}/3$ and hence $T\ge R+2$ for large $q$.  Proposition~\ref{prop:basiccycles} and Lemma~\ref{lem:gridembed} give every half-length $4\le k\le K_0=(2q+1)q^{n-1}$ except $5$, and, after enlarging the threshold, $K_0\ge(n+3)(n+4)p$.  Lemma~\ref{lem:bridge-interval} and Corollary~\ref{cor:bridge}, with $r_0=n+3$, therefore give every half-length through $(R+1)pT-\Delta$.  Since $pT\ge q^n/3$, $R\ge3\sqrt q$, and $\Delta<q$, we have
\[
(R+1)pT-\Delta\ge q^{n+1/2}+\frac{q^n}{3}-q\ge q^{n+1/2}
\]
for all sufficiently large $q$.  Corollary~\ref{cor:Wenger-long} then supplies every remaining half-length up to $q^{n+1}$.

It remains to consider $n=1$.  If $e=1$, then $q=p$.  For all sufficiently large $q$ we have $p\ge3$, and Wang~\cite{Wang17} proved that $W_1(p)=L_1(p)$ contains a $2k$-cycle for every $3\le k\le p^2$, so there is nothing more to prove.

Now let $e\ge2$ and again put $R=\lceil3\sqrt q\rceil$.  Since $p\le\sqrt q$ and $e\le\log_2q$, Lemma~\ref{lem:bridge-n1} applies for every $4\le r\le R$ when $q$ is sufficiently large.  With $T=mp^{e-2}$, Lemma~\ref{lem:bridge-n1} gives $pT\ge q/3$.
For each fixed $t$, the intervals $[rpt,(r+1)pt]$, $4\le r\le R$, meet end to end and hence cover $[4pt,(R+1)pt]$.  Since $R\ge7$ for large $q$, the ranges for consecutive values of $t$ also overlap, because $(R+1)t\ge4(t+1)$ for every $t\ge1$.  Thus Lemma~\ref{lem:bridge-n1}, as $1\le t\le T$, supplies every half-length from $4p$ through $(R+1)pT$.

Proposition~\ref{prop:n1-short} supplies every half-length through $2q+1$, and $2q+1\ge4p$ because $e\ge2$.  Hence the short range and the bridge form one interval.  Finally, $(R+1)pT\ge(R+1)q/3\ge q^{3/2}$, so this interval reaches the lower endpoint of Corollary~\ref{cor:Wenger-long}, which supplies every remaining half-length through $q^2$.

Thus for every fixed $n\ge1$ and all sufficiently large prime powers $q$, every half-length $4\le k\le q^{n+1}$ except $k=5$ occurs.  This proves Theorem~\ref{thm:large-field}; edge-transitivity gives the prescribed-edge form.
\end{proof}

\section{Concluding remarks}

We have proved the connected Wang--Lazebnik--Thomason cycle-length conjecture for every fixed $n\ge1$ over all sufficiently large finite
fields, and obtained an explicit non-asymptotic cycle interval together with Hamiltonicity throughout the connected range $1\le n\le q-1$.
By edge-transitivity, all these cycle lengths may also be realized through any prescribed edge.

The main remaining problem is to remove the sufficiently-large-field restriction.  The connection with line-rainbow cycles in Hamming graphs,
especially the exact boundary case $W_{q-1}(q)\cong\cI_q(q)$, may be useful in this direction.

The methods may also extend to other Wenger-type graphs.  A natural test case is the family of linearized Wenger graphs $L_m(q)$ introduced in~\cite{CLWWW15}.  For $q=p^e$ and $1\le m\le e$, these graphs are connected~\cite{CLWWW15}, while Wang~\cite{Wang17} proved that, for $p\ge3$, they contain a $2k$-cycle for every $3\le k\le p^2$.

\begin{conjecture}
Every connected linearized Wenger graph $L_m(q)$ contains a cycle of
every even length from its girth to $2q^{m+1}$.
\end{conjecture}
\section*{Declaration of generative AI and AI-assisted technologies in the manuscript preparation process}

During the preparation of this work, the authors used OpenAI's ChatGPT (GPT-5.6 and GPT-6) to assist with checking, organizing the literature, and language editing. In particular, it was mainly used to search for literature on near-Hamiltonian cycles when the finite field is sufficiently large; we are aware that such results are known to exist. The first draft was completed in October 2026. The authors reviewed and verified the content and take full responsibility for the manuscript.

\section*{Acknowledgements}

This work is supported by the Natural Science Research Project of Colleges and Universities of Guizhou Education Department (No. Qianjiaoji[2024]267), Guizhou Provincial Basic Research Program (Grant Nos. QN[2025]020, ZD[2025]085, MS[2026]141, KJLYRC[2026]091), National Natural Science Foundation of China (Grant No. 12461006), and Yangzhou Innovation Capability Enhancement Fund (Grant No. YZ2024245).

\end{document}